\documentclass[11pt, a4paper]{article}

\usepackage{bm, amsmath, amsthm, amssymb, accents, comment}
\RequirePackage{amsthm,amsmath,amsfonts,amssymb}
\RequirePackage[round,semicolon]{natbib}
\RequirePackage{url}
\RequirePackage{graphicx}
\usepackage{subcaption}

\newtheorem{theorem}{Theorem}[section]

\newtheorem{corollary}{Corollary}[section]

\def\T{{ \mathrm{\scriptscriptstyle T} }}
\newcommand{\R}{\mathbb{R}}
\newcommand{\Cc}{\mathcal{C}}
\newcommand{\one}{\mathbf{1}}
\newcommand{\lest}{\le_{\rm st}}
\newcommand{\sgn}{\mathop{\rm sgn}}
\newcommand{\pr}{{\rm Pr}}
\newcommand{\dd}{{\rm d}}
\newcommand{\tr}{{\rm tr}}

\usepackage{typearea}
\typearea{12}

\begin{document}
	
	\title{Stochastic monotonicity of noncentral Wishart eigenvalues}
	
	\author{Takeru Matsuda\thanks{Department of Mathematical Informatics, Graduate School of Information Science and Technology, The University of Tokyo \& Statistical Mathematics Unit, RIKEN Center for Brain Science, e-mail: \texttt{matsuda@mist.i.u-tokyo.ac.jp}}}
	
	\date{}
	
	\maketitle
	
	\begin{abstract}
The noncentral chi-square distribution is known to be strictly stochastically increasing in the noncentrality parameter.
In this study, we prove its generalization to the noncentral Wishart distribution, conjectured by Perlman and Olkin (1980), in a strict form.
Specifically, the expectation of a nonconstant nondecreasing function of the eigenvalues of the noncentral Wishart matrix strictly increases if the eigenvalues of the noncentrality parameter increase.
This result implies that the power of an invariant test in multivariate analysis of variance with a monotone acceptance region is strictly increasing in each noncentrality parameter, which covers Pillai's trace test.
The proof is based on coupling of the singular value processes of matrix Brownian motions.
	\end{abstract}

\section{Introduction}\label{sec:intro}

The noncentral chi-square distribution $\chi^2_k(\Delta)$ with $k$ degrees of freedom and noncentrality parameter $\Delta\ge0$ is defined as the distribution of $\|X\|^2$ for $X \sim {\rm N}_k (\mu, I_k)$ where $\|\mu\|^2=\Delta$.
Since the family $\{\chi^2_k(\Delta) \mid \Delta\ge0\}$ has strictly monotone likelihood ratio \citep{Karlin1968}, $\|X\|^2$ is stochastically increasing in $\Delta$: $E_\Delta\{g(\|X\|^2)\}$ is nondecreasing in $\Delta$ for every nondecreasing function $g$, and strictly increasing unless $g$ is constant.
Consequently, the powers of the chi-square and $F$ tests are strictly increasing in the noncentrality parameter \citep{PerlmanOlkin1980}.

We consider the generalization of this result to the noncentral Wishart distribution.
The noncentral Wishart distribution $W_p(k,I_p,\Omega)$ with $k$ degrees of freedom and noncentrality parameter $\Omega\succeq O$ is defined as the distribution of $S=X^\T X$ for $X=M+G$, where $M\in\R^{k\times p}$ satisfies $M^\T M=\Omega$ and $G\in\R^{k\times p}$ has independent standard normal entries \citep{muirhead2009aspects}.
Let $l=(l_1,\dots,l_p)$ and $\lambda=(\lambda_1,\dots,\lambda_p)$ be the eigenvalues of $S$ and $\Omega$, respectively, in decreasing order.
The density of $l$ can be written explicitly in terms of the hypergeometric function of two matrix arguments \citep{james1964distributions}.
However, this density does not satisfy total positivity of order two in each pair $(l_i,\lambda_j)$ in general, which is the multivariate counterpart of the monotone likelihood ratio (see Appendix~\ref{app:TP2}).
It is not clear whether $l$ is stochastically increasing in $\lambda$, that is, whether $E_\lambda\{g(l)\}$ is nondecreasing in each $\lambda_j$ for every $g$ that is nondecreasing in each argument.

This question was raised by \citet{PerlmanOlkin1980} in the context of multivariate analysis of variance with known covariance matrix, which corresponds to testing $M=O$ based on the observation $X$.
In this setting, $l$ is a maximal invariant and the power of any invariant test depends on $M$ only through $\lambda$.
Thus, stochastic monotonicity of $l$ is equivalent to the statement that the power of every invariant test with a monotone acceptance region is nondecreasing in each $\lambda_j$.
\citet{PerlmanOlkin1980} used the FKG inequality to show that every invariant test with a monotone acceptance region is unbiased.
They conjectured the stronger property that $E_\lambda\{g(l)\}$ is nondecreasing in each $\lambda_j$ and suggested proving it through total positivity.
They proved this monotonicity for rank-one alternatives $\lambda=(\lambda_1,0,\ldots,0)$.
\citet{JohnstoneNadler2017} also focused on rank-one alternatives to study the power of Roy's test.

In this study, we prove the strict form of the conjecture, which yields strictly increasing power functions in multivariate analysis of variance.
The weak form of the conjecture follows from a result in random matrix theory on Gaussian perturbations of matrices \citep{Sniady2002,BanksEtAl2021,BanksEtAl2024}, although this implication does not seem to have been pointed out.
Our proof couples the singular value processes of matrix Brownian motions driven by a common Brownian motion.
Since their diffusion coefficient is the identity, the coupling can be analysed path by path, and this yields the strict inequality.

\section{Main result}\label{sec:main}

For a matrix $A\in\R^{k\times p}$ with $k\ge p$, let $\sigma(A)=(\sigma_1(A),\ldots,\sigma_p(A))$ be its singular values, where $\sigma_1(A)\ge\cdots\ge\sigma_p(A)\ge0$.
For $x,y\in\R^p$, we write $x\le y$ if $x_i\le y_i$ for $i=1,\ldots,p$.
Let $\Cc=\{x\in\R^p\mid x_1>\cdots>x_p>0\}$.
Since $M+G$ has a density, $\sigma(M+G)\in\Cc$ almost surely.
For random vectors $X_1$ and $X_2$ in $\R^p$, $X_1\lest X_2$ means that $E\{f(X_1)\}\le E\{f(X_2)\}$ for every bounded nondecreasing function $f$.
Equivalently, $X_1$ and $X_2$ can be constructed on a common probability space with $X_1\le X_2$ almost surely \citep{KamaeEtAl1977}.

\begin{theorem}\label{thm:main}
	Suppose that $k\ge p$, that $M,\tilde M\in\R^{k\times p}$ satisfy $\sigma(M)\le\sigma(\tilde M)$, and that $G\in\R^{k\times p}$ has independent standard normal entries.
	Then $\sigma(M+G)\lest\sigma(\tilde M+G)$.
	If, in addition, $\sigma(M)\neq\sigma(\tilde M)$, then
	\begin{equation}\label{eq:main}
		E[g\{\sigma(M+G)\}]<E[g\{\sigma(\tilde M+G)\}]
	\end{equation}
	for every nondecreasing function $g:\Cc\to\R$ that is not constant on $\Cc$, provided that the expectations exist and are not both $+\infty$ or both $-\infty$.
\end{theorem}

\begin{proof}
	We give the proof for $k>p$.
	The changes needed for $k=p$ are given in Appendix~\ref{app:square}.
	Let $B_t$ be a $k\times p$ matrix of independent standard Brownian motions, so that $M+B_1$ has the law of $M+G$.
	\citet{Bru1989} showed that the eigenvalues $\nu_1(t)>\cdots>\nu_p(t)$ of $(M+B_t)^\T(M+B_t)$ satisfy
	\[
	\dd\nu_i=2\nu_i^{1/2}\,\dd w_i+\Bigl(k+\sum_{j\ne i}\frac{\nu_i+\nu_j}{\nu_i-\nu_j}\Bigr)\dd t
	\quad(i=1,\ldots,p)
	\]
	where $w$ is a $p$-dimensional Brownian motion, and by Theorem~1 and Proposition~1 of \citet{Bru1991}, they stay distinct and positive for all time if $\sigma(M)\in\Cc$.
	By It\^o's formula applied to $r_i=\nu_i^{1/2}$, the singular values $r(t)=\sigma(M+B_t)$ satisfy
	\begin{equation}\label{eq:sde}
		\dd r_i=\dd w_i+b_i(r)\,\dd t,\quad
		b_i(r)=\frac{k-p}{2r_i}+\sum_{j\ne i}\frac{r_i}{r_i^2-r_j^2}\quad(i=1,\ldots,p).
	\end{equation}
	
	We first show that $\sigma(M+G)\lest\sigma(\tilde M+G)$.
	We may assume that $\sigma(M)$ and $\sigma(\tilde M)$ lie in $\Cc$.
	Otherwise, we add $\epsilon(p,p-1,\ldots,1)$ to the singular values of $M$ and $\tilde M$ without changing their singular vectors and let $\epsilon\to0$, since $\lest$ is preserved under weak convergence \citep{KamaeEtAl1977}.
	Let $r$ and $\tilde r$ be the solutions of \eqref{eq:sde} driven by the same $w$ with $r(0)=\sigma(M)$ and $\tilde r(0)=\sigma(\tilde M)$, which have the laws of the processes $\sigma(M+B_t)$ and $\sigma(\tilde M+B_t)$.
	We show that $r(t)\le\tilde r(t)$ for all $t\ge0$ by the comparison theorem for cooperative systems of differential equations \citep[Ch.~3]{Smith1995}, which we verify directly.
	Since the Brownian terms cancel in the difference $u=\tilde r-r$, we have
	\[
	u(t)=u(0)+\int_0^t\bigl[b\{\tilde r(\tau)\}-b\{r(\tau)\}\bigr]\,\dd\tau.
	\]
	Since $\Cc$ is convex, the mean value theorem gives $b\{\tilde r(\tau)\}-b\{r(\tau)\}=A(\tau)u(\tau)$, where
	\[
	A(\tau)=\int_0^1\nabla b\{r(\tau)+\theta u(\tau)\}\,\dd\theta
	\]
	and $\nabla b$ is the Jacobian matrix of $b$.
	Thus $u$ solves the linear equation $u'(t)=A(t)u(t)$, whose coefficient matrix is continuous in $t$.
	For $i\ne j$, $\partial b_i/\partial r_j=2r_ir_j/(r_i^2-r_j^2)^2\ge0$ on $\Cc$, so the off-diagonal entries of $A(t)$ are nonnegative.
	For $T>0$, the paths $r$ and $\tilde r$ stay in a compact subset of $\Cc$ for $0\le t\le T$, so we can choose $\kappa$ such that $A(t)+\kappa I_p$ is entrywise nonnegative.
	Then $v(t)=e^{\kappa t}u(t)$ satisfies
	\[
	v(t)=u(0)+\int_0^t\{A(\tau)+\kappa I_p\}v(\tau)\,\dd\tau\quad(0\le t\le T).
	\]
	The Picard iterates $v_0(t)=u(0)$ and $v_{n+1}(t)=u(0)+\int_0^t\{A(\tau)+\kappa I_p\}v_n(\tau)\,\dd\tau$ are entrywise nonnegative by induction, because $u(0)=\sigma(\tilde M)-\sigma(M)\ge0$ and $A(\tau)+\kappa I_p$ is entrywise nonnegative, and they converge to $v$ uniformly on $[0,T]$ because $A$ is bounded there.
	Hence $v(t)\ge0$, and since $T$ is arbitrary,
	\begin{equation}\label{eq:comparison}
		r(t)\le\tilde r(t)\quad(t\ge0).
	\end{equation}
	Therefore, $r(1)\le\tilde r(1)$ is a monotone coupling of $\sigma(M+G)$ and $\sigma(\tilde M+G)$, which gives $\sigma(M+G)\lest\sigma(\tilde M+G)$.
	
	For the strict inequality \eqref{eq:main}, let $H_x\in\R^{k\times p}$ have diagonal $x\in\R^p$ and zeros elsewhere.
	As shown in Appendix~\ref{app:reduction}, it suffices to show that
	\begin{equation}\label{eq:strict}
		E[g\{\sigma(H_x+B_s)\}]<E[g\{\sigma(H_y+B_s)\}]\quad(s>0)
	\end{equation}
	for bounded $g$ and $x,y\in\Cc$ with $x\le y$ and $x\ne y$.
	Fix $s>0$ and such $x$ and $y$.
	For a continuous path $w$ with $w(0)=0$, let $F(x,w)$ be the solution of $r(t)=x+w(t)+\int_0^tb\{r(\tau)\}\,\dd\tau$, that is, of \eqref{eq:sde} driven by $w$ and started at $x$.
	It exists and is unique up to its exit time from $\Cc$, because $b$ is locally Lipschitz on $\Cc$.
	Since $\sigma(H_x)=x$, the process $\sigma(H_x+B_t)$ has the law of $F(x,w)$ for a $p$-dimensional Brownian motion $w$.
	By \eqref{eq:comparison}, $F(x,w)(s)\le F(y,w)(s)$.
	It remains to show that $g\{F(x,w)(s)\}<g\{F(y,w)(s)\}$ with positive probability.
	
	Take $a,a'\in\Cc$ with $g(a)<g(a')$, and let $U=\{v\in\Cc\mid g(v)>g(a)\}$.
	Since $g$ is nondecreasing, $v\in U$ and $v\le v'$ imply $v'\in U$.
	Both $U$ and $\Cc\setminus U$ are nonempty, so some $z\in\Cc$ lies in the closure of both because $\Cc$ is connected.
	Hence $z+\delta\one\in{\rm int}\,U$ for every $\delta>0$.
	Fix $h_0\in(0,z_p)$.
	Then $z-\delta\one\in{\rm int}(\Cc\setminus U)$ for $0<\delta\le h_0$.
	
	We choose the driving path so that the solution started at $x$ ends at $z-h\one$.
	Namely, for $0\le h\le h_0$, let $\xi_h(t)=x+(t/s)(z-h\one-x)$ $(0\le t\le s)$, which lies in $\Cc$ because $\Cc$ is convex, and let $w_h(t)=\xi_h(t)-x-\int_0^tb\{\xi_h(\tau)\}\,\dd\tau$.
	Then $w_h$ is continuously differentiable and $F(x,w_h)=\xi_h$.
	Let $\eta_h=F(y,w_h)$.
	In Appendix~\ref{app:eta}, we show that $\eta_h$ is defined on $[0,s]$ and stays in a compact subset of $\Cc$ that does not depend on $h$.
	
	The gap $u_h=\eta_h-\xi_h$ solves $u_h'=A_h(t)u_h$, where $A_h(t)=\int_0^1\nabla b\{\xi_h(t)+\theta u_h(t)\}\,\dd\theta$.
	The off-diagonal entries of $A_h$ are positive because $\partial b_i/\partial r_j>0$ on $\Cc$ for $i\ne j$.
	The proof of \eqref{eq:comparison} uses only the continuity of the driving path, so it applies here as well and gives $u_h\ge0$.
	With $\kappa$ chosen so that $A_h+\kappa I_p\ge0$ entrywise on $[0,s]$, the function $v_h(t)=e^{\kappa t}u_h(t)$ satisfies $v_h'=(A_h+\kappa I_p)v_h\ge0$, so $v_h$ is nondecreasing.
	Since $u_h(0)=y-x$ is nonnegative and nonzero, $v_{h,j}(0)>0$ for some $j$, and hence $v_{h,j}(t)\ge v_{h,j}(0)>0$ for all $t$.
	For $i\ne j$, it follows that $v_{h,i}'(t)\ge(A_h)_{ij}(t)\,v_{h,j}(t)>0$, so $v_{h,i}(s)>v_{h,i}(0)\ge0$.
	Thus every coordinate of $u_h(s)$ is positive.
	Since $w_h$ depends continuously on $h$, so does $u_h(s)$.
	Therefore $\gamma_0=\min_{0\le h\le h_0}\min_iu_{h,i}(s)$ is positive.
	Now fix $h$ with $0<h<\min(h_0,\gamma_0)$.
	Then $\xi_h(s)=z-h\one$ lies in ${\rm int}(\Cc\setminus U)$, while $\eta_h(s)\ge z+(\gamma_0-h)\one$ lies in ${\rm int}\,U$.
	
	Finally, the map $w\mapsto\{F(x,w)(s),F(y,w)(s)\}$ is continuous at $w_h$ in the supremum norm on $[0,s]$.
	Since $w_h$ is continuously differentiable, the law of $w-w_h$ is equivalent to that of $w$ by the Cameron--Martin theorem, and $\pr(\sup_{t\le s}|w(t)|<\delta)>0$ for every $\delta>0$.
	Hence $w$ lies in any given neighbourhood of $w_h$ with positive probability.
	Consequently, $g\{F(x,w)(s)\}\le g(a)<g\{F(y,w)(s)\}$ with positive probability.
\end{proof}

\begin{corollary}\label{cor:PO}
	Suppose that $k\ge p$, $S\sim W_p(k,I_p,\Omega)$ and $\tilde S\sim W_p(k,I_p,\tilde\Omega)$, and denote the eigenvalues of $S$, $\tilde S$, $\Omega$ and $\tilde\Omega$ by $l$, $\tilde l$, $\lambda$ and $\tilde\lambda$.
	If $\lambda\le\tilde\lambda$, then $l\lest\tilde l$.
	If, in addition, $\lambda\neq\tilde\lambda$, then
	\[
	E\{g(l)\}<E\{g(\tilde l)\}
	\]
	for every nondecreasing function $g:\Cc\to\R$ that is not constant on $\Cc$, provided that the expectations exist and are not both $+\infty$ or both $-\infty$.
\end{corollary}
\begin{proof}
	We may write $S=X^\T X$ and $\tilde S=\tilde X^\T\tilde X$, where $X=M+G$ and $\tilde X=\tilde M+G$ with $M^\T M=\Omega$ and $\tilde M^\T\tilde M=\tilde\Omega$.
	Then $l_i=\sigma_i(X)^2$, $\tilde l_i=\sigma_i(\tilde X)^2$, $\lambda_i=\sigma_i(M)^2$ and $\tilde\lambda_i=\sigma_i(\tilde M)^2$.
	Hence the result follows from Theorem~\ref{thm:main} applied to the function $x\mapsto g(x_1^2,\ldots,x_p^2)$, which is nondecreasing and not constant on $\Cc$.
\end{proof}

When $k<p$, the same conclusion holds for the $k$ nonzero eigenvalues of $S$, since $X^\T X$ and $XX^\T$ have the same nonzero eigenvalues and $XX^\T\sim W_k(p,I_k,MM^\T)$.
Corollary~\ref{cor:PO} thus establishes the conjecture of \citet{PerlmanOlkin1980} in its strict form.

\section{Application to multivariate analysis of variance}\label{sec:testing}

Testing a linear hypothesis in the multivariate linear model with normal errors reduces to the following canonical form \citep{Anderson2003,PerlmanOlkin1980}.
Let $Y\in\R^{r\times p}$ and $Z\in\R^{n\times p}$ be random matrices whose $r+n$ rows are independent normal vectors with common covariance matrix $\Sigma$, where $E(Y)=M$ and $E(Z)=O$.
We test $M=O$.
Here $r$ is the number of linear restrictions and $n$ is the error degrees of freedom.
For simplicity, we assume $n\ge p$.
The case $n<p$ can be treated in the same way \citep{PerlmanOlkin1980}.

The problem is invariant under $(Y,Z)\mapsto(\Gamma_1YA^\T,\Gamma_2ZA^\T)$ for nonsingular $A$ and orthogonal $\Gamma_1$ and $\Gamma_2$.
A maximal invariant is the vector $d=(d_1,\ldots,d_t)$ of the nonzero eigenvalues of $Y^\T Y(Y^\T Y+Z^\T Z)^{-1}$, where $t=\min(p,r)$.
Thus, an invariant test has an acceptance region of the form $\{d\in A\}$, and we call $A$ monotone if $d\in A$ and $d'\le d$ imply $d'\in A$, and nontrivial if $A$ and its complement are both nonempty.
For example, Wilks' likelihood ratio, Lawley--Hotelling trace, Roy's largest root and Pillai's trace tests reject for large values of
\[
-\sum_i\log(1-d_i),\quad \sum_i\frac{d_i}{1-d_i},\quad d_1,\quad \sum_id_i ,
\]
respectively \citep{Anderson2003}.
Each statistic is nondecreasing in each $d_i$, so all four acceptance regions are monotone.
The power of an invariant test depends on $(M,\Sigma)$ only through the $t$ largest eigenvalues $\delta=(\delta_1,\ldots,\delta_t)$ of $M^\T M\Sigma^{-1}$.

Theorem~\ref{thm:main} implies the following result, which \citet[Remark~4.4]{PerlmanOlkin1980} noted would follow from their conjecture.

\begin{corollary}\label{cor:MANOVA}
	For every nontrivial invariant test with a monotone acceptance region, the power at $\tilde\delta$ is strictly larger than at $\delta$ if $\delta\le\tilde\delta$ and $\delta\ne\tilde\delta$.
\end{corollary}

\begin{proof}
	We follow the argument of Theorem~4.1 of \citet{PerlmanOlkin1980}.
	Let $A$ be the acceptance region, and let $g(x)=0$ if $x\in A$ and $g(x)=1$ otherwise, so that the power is $E\{g(d)\}$.
	Since $A$ is monotone and nontrivial, $g$ is nondecreasing and not constant.
	We assume that $\Sigma=I_p$ without loss of generality.
	Then $Y=M+G$, where $G\in\R^{r\times p}$ has independent standard normal entries, and $\delta_j=\sigma_j(M)^2$ for $j=1,\ldots,t$.
	We write $\tilde M$ for a mean matrix with $\tilde\delta_j=\sigma_j(\tilde M)^2$.
	
	For $s\in\R^t$, let $D_s$ be the $p\times p$ diagonal matrix with diagonal $(s_1^2,\ldots,s_t^2,0,\ldots,0)$, and for $Z_0\in\R^{n\times p}$ with $Z_0^\T Z_0$ nonsingular, let $h(s,Z_0)$ be the vector of the nonzero eigenvalues of $D_s(D_s+Z_0^\T Z_0)^{-1}$ in decreasing order.
	Write $Y^\T Y=RD_{\sigma(Y)}R^\T$, where the orthogonal matrix $R$ is a measurable function of $Y$.
	Then $Y^\T Y(Y^\T Y+Z^\T Z)^{-1}=RD_{\sigma(Y)}\{D_{\sigma(Y)}+(ZR)^\T ZR\}^{-1}R^\T$, so that $d=h\{\sigma(Y),ZR\}$.
	Since $Z$ is independent of $Y$ and its law is invariant under $Z\mapsto ZQ$ for orthogonal $Q$, the pair $(Y,ZR)$ has the same law as $(Y,Z)$.
	Hence, by Fubini's theorem,
	\[
	E\{g(d)\}=\int E\bigl(g[h\{\sigma(M+G),Z_0\}]\bigr)\,P_Z(\dd Z_0),
	\]
	where $P_Z$ is the law of $Z$.
	
	Fix $Z_0$ with $Z_0^\T Z_0$ nonsingular, and put $g_{Z_0}(s)=g\{h(s,Z_0)\}$.
	The matrix $D_s(D_s+Z_0^\T Z_0)^{-1}$ is similar to $T_s(I_p+T_s)^{-1}$, where $T_s=(Z_0^\T Z_0)^{-1/2}D_s(Z_0^\T Z_0)^{-1/2}$.
	If $s\le\tilde s$, then $T_s\le T_{\tilde s}$ in the Loewner order, so each eigenvalue of $T_s$ is at most the corresponding eigenvalue of $T_{\tilde s}$, and $h(s,Z_0)\le h(\tilde s,Z_0)$.
	Thus $g_{Z_0}$ is nondecreasing.
	Since $\sigma(M)\le\sigma(\tilde M)$ and $\sigma(M)\ne\sigma(\tilde M)$, Theorem~\ref{thm:main} applied to $M+G$ or its transpose gives $E[g_{Z_0}\{\sigma(M+G)\}]\le E[g_{Z_0}\{\sigma(\tilde M+G)\}]$, with strict inequality if $g_{Z_0}$ is not constant on $\Cc$.
	
	Take $u$ and $u'$ in the range of $d$ with $g(u)<g(u')$.
	When $Z_0^\T Z_0=I_p$, $h(s,Z_0)=\{s_i^2/(1+s_i^2)\}_{i=1}^t$, so there are $s,s'\in\Cc$ with $h(s,Z_0)<u$ and $h(s',Z_0)>u'$ in every coordinate.
	Since $h$ is continuous in $Z_0$, these strict inequalities hold for all $Z_0$ in a neighbourhood of such a point, which has positive probability.
	For these $Z_0$, $g_{Z_0}(s)\le g(u)<g(u')\le g_{Z_0}(s')$, so $g_{Z_0}$ is not constant.
	Integrating over $Z_0$ gives the strict inequality.
\end{proof}

\citet{DasGuptaEtAl1964} had obtained a special case of Corollary~\ref{cor:MANOVA}, for invariant tests whose acceptance regions are convex in each row of $Y$ \citep[see also Remark~1.3 of][]{PerlmanOlkin1980}.
However, the acceptance region $\{\sum_id_i\le c\}$ of Pillai's trace test has this property only when $c\le1$ \citep{Perlman1974,PerlmanOlkin1980}.
Pillai's trace test is admissible \citep{Schwartz1967b} and locally best invariant \citep{Schwartz1967a}, and it is widely used in practice because of its robustness to departures from the model assumptions \citep{Olson1974}.
For example, it is the default in the function \texttt{summary.manova} of \texttt{R}.

\begin{corollary}\label{cor:Pillai}
	For Pillai's trace test with level in $(0,1)$, the power at $\tilde\delta$ is strictly larger than at $\delta$ if $\delta\le\tilde\delta$ and $\delta\ne\tilde\delta$.
\end{corollary}

The same conditioning argument applies to other invariant testing problems that reduce to the canonical form above \citep[Section~5]{PerlmanOlkin1980}.
For example, in testing independence between two sets of variates \citep{AndersonDasGupta1964}, every nontrivial invariant test whose acceptance region is monotone in the sample canonical correlations has power that is strictly increasing in each population canonical correlation.
The same holds for the growth curve model \citep{Fujikoshi1973}.

\section*{Acknowledgement}

Takeru Matsuda was supported by JSPS KAKENHI Grant Numbers 22K17865, 24K02951, 25K22750, and 26H02517, and JST Grant Numbers JPMJMS2024 and JPMJAP25B1.
During the preparation of this work the author used Claude Opus 5.5 (Anthropic) in order to search the literature, to draft and revise the text, and to develop and write out detailed versions of the technical arguments in the proofs.
After using this tool the author reviewed and edited the content as necessary and takes full responsibility for the content of the publication.

\appendix
\numberwithin{equation}{section}
\renewcommand\theequation{\thesection\arabic{equation}}

\bibliographystyle{plainnat}
\bibliography{noncentral_Wishart_ref}

\section{Non-monotonicity of the likelihood ratio}\label{app:TP2}

The density of $l$ is $\varphi_\lambda(l)=\exp(-\tr\Lambda/2)\,{}_0F_1(k/2;\Lambda/4,L)\,\varphi_0(l)$, where $\Lambda=\operatorname{diag}(\lambda)$, $L=\operatorname{diag}(l)$ and $\varphi_0$ is the density for $\lambda=0$ \citep{james1964distributions}.
The approach suggested by \citet[Remark~3.2]{PerlmanOlkin1980} requires the likelihood ratio $\varphi_{\tilde\lambda}(l)/\varphi_\lambda(l)$ to be nondecreasing in each $l_i$ whenever $\lambda\le\tilde\lambda$, which holds if $\partial^2\log{}_0F_1(k/2;\Lambda/4,L)/\partial l_i\partial\lambda_j\ge0$ for all $i$ and $j$.
This condition fails in general.
For completeness, we give an explicit instance.
Let $p=k=2$ and $\Lambda=\operatorname{diag}(\lambda_1,0)$.
Because $\Lambda$ has rank one, the hypergeometric function reduces to an average of the scalar function over the unit circle:
\[
{}_0F_1(1;\Lambda/4,L)=\frac{2}{\pi}\int_0^{\pi/2}{}_0F_1\Bigl\{1;\frac{\lambda_1}{4}
(l_1\cos^2\theta+l_2\sin^2\theta)\Bigr\}\,\dd\theta .
\]
A numerical evaluation gives $\partial^2\log{}_0F_1/\partial l_2\partial\lambda_1=-1.97\times10^{-3}$ at $\lambda_1=2$ and $(l_1,l_2)=(20,0.1)$.
Hence, for $\lambda=(2,0)$ and $\tilde\lambda=(2+\varepsilon,0)$ with small $\varepsilon>0$, the likelihood ratio $\varphi_{\tilde\lambda}(l)/\varphi_\lambda(l)$ is decreasing in $l_2$ near this point.
The family of densities of $l$ is therefore not ordered by the multivariate likelihood ratio order, although it is ordered by the usual stochastic order by Theorem~\ref{thm:main}.

\section{Details of the proof of Theorem~\ref{thm:main}}\label{app:lemmas}

\subsection{Derivation of (\ref{eq:main}) from (\ref{eq:strict})}\label{app:reduction}

Let $g$ be bounded.
Since the law of $B$ is invariant under $B\mapsto PBQ$ for orthogonal $P$ and $Q$, $\sigma(M+G)$ has the law of $\sigma(H_{\sigma(M)}+B_1)$.
Hence, if $\sigma(M)$ and $\sigma(\tilde M)$ lie in $\Cc$, the strict inequality follows directly from \eqref{eq:strict} with $s=1$.
In general, fix $t_0\in(0,1)$.
The singular values of $M+B_{t_0}$ lie in $\Cc$ almost surely.
Put $\Psi(x)=E[g\{\sigma(H_x+B_{1-t_0})\}]$.
By the Markov property and the same invariance, $E[g\{\sigma(M+G)\}]=E[\Psi\{\sigma(M+B_{t_0})\}]$ and $E[g\{\sigma(\tilde M+G)\}]=E[\Psi\{\sigma(\tilde M+B_{t_0})\}]$.
Since $t_0^{-1/2}B_{t_0}$ has the law of $G$, the first part of the proof of Theorem~\ref{thm:main} applied to $t_0^{-1/2}M$ and $t_0^{-1/2}\tilde M$ gives $\sigma(M+B_{t_0})\lest\sigma(\tilde M+B_{t_0})$.
Hence these vectors admit a monotone coupling $X_1\le X_2$.
Their laws differ, because $E\{|\sigma(M+B_{t_0})|^2\}=\|M\|_{\rm F}^2+kpt_0<\|\tilde M\|_{\rm F}^2+kpt_0 =E\{|\sigma(\tilde M+B_{t_0})|^2\}$.
Since $\Psi$ is strictly increasing on $\Cc$ by \eqref{eq:strict}, $E\{\Psi(X_1)\}<E\{\Psi(X_2)\}$.
For general $g$, take a coupling $Y_1\le Y_2$ of $\sigma(M+G)$ and $\sigma(\tilde M+G)$.
If both expectations are finite, apply the bounded case to $g_N=(g\wedge N)\vee(-N)$ with $N$ sufficiently large, noting that $g(Y_2)-g(Y_1)\ge g_N(Y_2)-g_N(Y_1)$.
Otherwise, \eqref{eq:main} is immediate from $g(Y_1)\le g(Y_2)$.

\subsection{Boundedness of $\eta_h$}\label{app:eta}

We show that, for $k>p$, the path $\eta_h=F(y,w_h)$ in \S\ref{sec:main} is defined on $[0,s]$ and stays in a compact subset of $\Cc$ that does not depend on $h\in[0,h_0]$.
The drift $b$ in \eqref{eq:sde} is a gradient, $b=\nabla\Phi$, where
\[
\Phi(x)=\frac12\sum_{i<j}\log(x_i^2-x_j^2)+\frac{k-p}{2}\sum_{i=1}^p\log x_i.
\]

Since $\eta_h'=w_h'+b(\eta_h)$ and $v^\T b(v)=p(k-p)/2+\sum_{i<j}(v_i^2-v_j^2)/(v_i^2-v_j^2)=p(k-1)/2$ for $v\in\Cc$,
\[
\frac{\dd|\eta_h|^2}{\dd t}=2\eta_h^\T w_h'+2\eta_h^\T b(\eta_h)=2\eta_h^\T w_h'+p(k-1) \le|\eta_h|^2+|w_h'|^2+p(k-1),
\]
and $\eta_h$ is bounded on $[0,s]$ by Gronwall's inequality.
Moreover, since $b=\nabla\Phi$,
\[
\frac{\dd\Phi(\eta_h)}{\dd t}=|b(\eta_h)|^2+b(\eta_h)^\T w_h'\ge-\frac{|w_h'|^2}{4},
\]
so $\Phi(\eta_h)\ge\Phi(y)-\int_0^s|w_h'(t)|^2\,\dd t/4$ on $[0,s]$.
Since $\Phi$ is bounded above on bounded sets and tends to $-\infty$ at the boundary of $\Cc$, $\eta_h$ stays in a compact subset of $\Cc$ for $0\le t\le s$.
These bounds depend on $h$ only through $\int_0^s|w_h'(t)|^2\,\dd t$, which is bounded for $0\le h\le h_0$ because $w_h'$ depends continuously on $h$.

\section{The square case}\label{app:square}

When $k=p$, the term $(k-p)/(2r_i)$ in the drift vanishes and the smallest singular value $\sigma_p(M+B_t)$ can reach zero.
Near zero, it behaves like the absolute value of a one-dimensional Brownian motion.
More precisely, it is the absolute value of the signed quantity $\det(M+B_t)/\prod_{i<p}\sigma_i(M+B_t)$, which crosses zero.
Hence \eqref{eq:sde} is replaced by
\begin{equation}\label{eq:reflected}
	r(t)=r(0)+w(t)+\int_0^tb\{r(\tau)\}\,\dd\tau+L(t)e_p,
\end{equation}
where $e_p=(0,\ldots,0,1)$ and $L$ is continuous and nondecreasing with $L(0)=0$ and increases only when $r_p(t)=0$.
Accordingly, $F(x,w)$ denotes the solution of \eqref{eq:reflected} with $r(0)=x$ and driving path $w$, and solutions take values in $\Cc_0=\{x\in\R^p\mid x_1>\cdots>x_{p-1}>x_p\ge0\}$.
We explain how the proof of Theorem~\ref{thm:main} and Appendix~\ref{app:lemmas} carry over.

\subsection{Equation for the singular values}\label{app:sq-sde}

By Theorem~1 of \citet{Bru1991}, $r(t)=\sigma(M+B_t)$ stays in $\Cc_0$ for all time if $\sigma(M)\in\Cc_0$.
Write $X=M+B_t$.
Equation \eqref{eq:sde} holds while $\sigma(X)\in\Cc$.
The singular values $\sigma_1,\ldots,\sigma_{p-1}$ are simple and positive on $\{\sigma(X)\in\Cc_0\}$.
Hence $s_p=\det X/\prod_{i<p}\sigma_i$ is smooth there, and $|s_p|=\sigma_p$.
Since $b$ has no term $(k-p)/(2r_i)$, $b$ is smooth across $\{r_p=0\}$, $b_p$ is odd in $r_p$, and $b_i$ is even in $r_p$ for $i<p$.
The vector $\hat s=(\sigma_1,\ldots,\sigma_{p-1},s_p)$ is a smooth function of $X$, so It\^o's formula gives $\dd\hat s=\dd\hat w+\beta\,\dd t$, where $\hat w$ is a local martingale and the quadratic variation rate of $\hat w$ and the drift $\beta$ are continuous in $X$.
Where $s_p\ne0$, \eqref{eq:sde} and the parity of $b$ show that this rate is the identity and $\beta=b(\hat s)$.
By continuity, the same holds where $s_p=0$.
Hence $\hat w$ is a $p$-dimensional Brownian motion and $\dd\hat s=\dd\hat w+b(\hat s)\,\dd t$.
Since $s_p$ spends zero time at zero \citep[Proposition~1]{Bru1991}, Tanaka's formula for $|s_p|$ and the parity properties of $b$ show that $r$ satisfies \eqref{eq:reflected} with $w=(\hat w_1,\ldots,\hat w_{p-1},\int\sgn(s_p)\,\dd\hat w_p)$ and $L$ the local time of $s_p$ at zero.

For a solution $r$ of \eqref{eq:reflected}, put $\varphi(t)=r_p(0)+w_p(t)+\int_0^tb_p\{r(\tau)\}\,\dd\tau$, which is the $p$th coordinate without the reflection term.
Then $r_p=\varphi+L$ with $L(t)=\max_{v\le t}\max\{-\varphi(v),0\}$, and the map $\varphi\mapsto\varphi+L$ is Lipschitz in the supremum norm \citep{Skorokhod1961}.
Hence, as for ordinary differential equations, $F(x,w)$ exists and is unique for $x\in\Cc_0$ up to its exit time from $\Cc_0$, because $b$ is locally Lipschitz on $\Cc_0$.
As in \S\ref{sec:main}, $\sigma(M+B_t)$ has the law of $F(x,w)$ if $\sigma(M)=x$.

\subsection{Comparison of solutions}\label{app:sq-comp}

The proof of \eqref{eq:comparison} in \S\ref{sec:main} does not cover the reflection term, so we argue as follows.
Let $x\le y$ in $\Cc_0$, let $w$ be a continuous path with $w(0)=0$, and let $L$ and $\tilde L$ be the reflection terms of $F(x,w)$ and $F(y,w)$.
The difference $u=F(y,w)-F(x,w)$ satisfies
\[
u(t)=u(0)+\int_0^tA(\tau)u(\tau)\,\dd\tau+\{\tilde L(t)-L(t)\}e_p,
\]
where $A(\tau)=\int_0^1\nabla b\{F(x,w)(\tau)+\theta u(\tau)\}\,\dd\theta$ as in the proof of \eqref{eq:comparison}.
Fix $T$ smaller than both exit times.
Since $\partial b_i/\partial r_j\ge0$ on $\Cc_0$ for $i\ne j$, the off-diagonal entries of $A$ are nonnegative, and $|A_{ij}|\le K$ on $[0,T]$ for some constant $K$.
Let $V(t)=\sum_iu_i^-(t)$, where $a^-=\max(-a,0)$.

For $i<p$, there is no reflection term.
Where $u_i<0$, we have $-u_i'=-\sum_jA_{ij}u_j\le K u_i^-+\sum_{j\ne i}A_{ij}u_j^-\le KV$, so $u_i^-(t)\le K\int_0^tV(\tau)\,\dd\tau$.
For $i=p$, suppose that $u_p(t)<0$, and let $a_0$ be the last time before $t$ at which $u_p=0$.
On $(a_0,t]$, we have $F(x,w)_p>F(y,w)_p\ge0$, so $L$ is constant there, while $\tilde L$ is nondecreasing.
Hence the reflection term can only increase $u_p$, and the same bound gives $u_p^-(t)\le K\int_{a_0}^tV(\tau)\,\dd\tau\le K\int_0^tV(\tau)\,\dd\tau$.
Summing over $i$ gives $V(t)\le pK\int_0^tV(\tau)\,\dd\tau$, so $V\equiv0$ on $[0,T]$ by Gronwall's inequality.
Thus $F(x,w)(t)\le F(y,w)(t)$ for every $t$ smaller than both exit times.
For a Brownian motion $w$, this gives $r(t)\le\tilde r(t)$ for all $t\ge0$, which replaces \eqref{eq:comparison}.

\subsection{Strict inequality}\label{app:sq-strict}

The derivation of \eqref{eq:main} from \eqref{eq:strict} in Appendix~\ref{app:reduction} is unchanged, because $\sigma(M+B_{t_0})\in\Cc$ almost surely.
The proof of \eqref{eq:strict} in \S\ref{sec:main} and Appendix~\ref{app:eta} also applies to $k=p$.
Although $\Phi$ no longer controls the $p$th coordinate, $\eta_h\ge\xi_h$ by the comparison above.
Hence $\eta_h$ stays away from $\{r_p=0\}$, and no reflection occurs.
The inequalities $F(x,w)(s)\le F(y,w)(s)$ at the beginning of the proof and $u_h\ge0$ also follow from the comparison above.

\end{document}